\documentclass[reqno,12pt]{amsart}
\usepackage{amsmath,amssymb,amsthm,mathtools}
\usepackage{mathrsfs}
\usepackage{bm}
\usepackage{amsmath}
\usepackage{tikz-cd}
\usepackage{booktabs}
\usepackage{xcolor}
\usepackage{hyperref}
\usepackage{float}
\usepackage{orcidlink}
\usepackage{comment}
\hypersetup{
    colorlinks=true,
    linkcolor=blue,
    citecolor=blue,
    urlcolor=blue}
\usepackage[margin=1.2in]{geometry}
\newtheorem{theorem}{Theorem}[section]
\newtheorem{lemma}[theorem]{Lemma}
\newtheorem{proposition}[theorem]{Proposition}
\newtheorem{corollary}[theorem]{Corollary}

\theoremstyle{definition}

\allowdisplaybreaks

\newcommand{\GD}{\mathbb{G}_{\mathrm D}}
\newcommand{\GR}{\mathbb{G}_{\mathrm R}}
\newcommand{\PP}{\mathbb{P}}

\title{The Local Dold congruences for balancing
	and Lucas-balancing sequences}

\author{Utkal Keshari Dutta, Subhasis panda}

\address{Department of Mathematics and Applied Statistics, School of Applied Sciences  KIIT Deemed to be University, Bhubaneswar-751024, India}
 \address{Department of Mathematics, School of Advanced Sciences, VIT-AP University, Amravati 522241, Andhra Pradesh, India}

\email{utkal.duttafma@kiit.ac.in, subhasispanda559@gmail.com}



\begin{document}

\begin{abstract}
	We study the local Dold congruences and realizability of the balancing and Lucas-balancing sequences. We show that the balancing sequence is Dold and realizable precisely at the prime $3$ and at primes congruent to $\pm1$ modulo $8$. This set has natural density $1/2$. For the Lucas-balancing sequence, the sets of Dold and realizable primes have natural densities $3/4$ and $7/12$, respectively. We also determine the least positive multiplier that makes each local part of these sequences Dold.
\end{abstract}

\maketitle

\setcounter{tocdepth}{1}

\section{Introduction}
For a sequence $a=(a_n)_{n\geq 1}$ of integers, its M\"obius transform is defined by
\begin{equation*}
\mathcal L_n(a)=\sum_{d\mid n}\mu(n/d)a_d,
\end{equation*}
where $\mu$ denotes the M\"obius function. The sequence $a$ is called a Dold sequence if
$\mathcal L_n(a)\equiv 0\pmod n$ for every $n\geq 1$, a condition that arises naturally in the study of periodic points in dynamical systems. Further, a sequence $a=(a_n)_{n\geq 1}$ of non-negative integers is called realizable if there exists a map whose $n$-th iterate has exactly $a_n$ fixed points for every
$n\geq 1$. By the orbit-counting criterion of Everest et al.~\cite{Everest2002}, this is equivalent to
$\frac{\mathcal L_n(a)}{n}\in\mathbb Z_{\geq 0}$ for all $n\geq 1$. Thus, realizability requires both the Dold congruences and the non-negativity of the M\"obius transforms.

For a sequence $a=(a_n)_{n\geq 1}$ of nonzero integers and a prime $p$, following Jaidee et al.~\cite[Section~2]{JaideeMossWard2026}, we define its $p$-part by
\begin{equation*}
	[a]_p=\bigl(p^{v_p(a_n)}\bigr)_{n\geq 1},
\end{equation*}
where $v_p$ denotes the $p$-adic valuation. We say that $a$ is Dold at $p$ if the sequence $[a]_p$
is a Dold sequence, and realizable at $p$ if the sequence
$[a]_p$ is realizable. We also write $\operatorname{Fail}([a]_p)$ for the least positive integer $m$ such that $m[a]_p$ is a Dold sequence,
whenever such an integer exists.

Jaidee et al.~\cite{JaideeMossWard2026} studied local realizability of integer sequences at primes and
introduced the idea of algebraic realizability. They considered examples involving Euler numbers and Bernoulli numbers. Later, Chuysurichayet al.~\cite{CJPW2026} studied the local Dold congruences and realizability of the Fibonacci and Lucas sequences. They studied which primes satisfy these properties and
calculated the corresponding densities and repair multipliers. In this paper, we study the same questions for the balancing and Lucas-balancing sequences.

Let $B=(B_n)_{n\geq 0}$ and $C=(C_n)_{n\geq 0}$ denote the balancing and Lucas-balancing sequences, respectively. The sequences $B_n$ and $C_n$ are defined by the recurrence $X_{n+1}=6X_n-X_{n-1}$ for $n\geq 1,$ with initial values $B_0=0,\, B_1=1$ and $C_0=1,\, C_1=3$.  Let $\alpha=3+2\sqrt{2}$ and $\beta=3-2\sqrt{2}$ be the roots of $x^2-6x+1$. Then Binet formulas are given by
\begin{equation*}
	B_n=\frac{\alpha^n-\beta^n}{\alpha-\beta}\,\, \text{and} \,\, C_n=\frac{\alpha^n+\beta^n}{2}.
\end{equation*}

Let $\mathbb P$ denote the set of all primes, and write
$\mathbb G_D(a)$ and $\mathbb G_R(a)$ for the sets of primes
at which $a$ is Dold and realizable, respectively. We also
define
\begin{equation*}
	\mathbb P_C=\{p\in\mathbb P:p\mid C_n
	\text{ for some }n\geq 1\}.
\end{equation*}
For a subset $S$ of $\mathbb P$, we write
\begin{equation*}
\delta_{\mathbb P}(S)
=\lim_{x\to\infty}
\frac{\#\{p\in S:p\leq x\}}{\pi(x)},	
\end{equation*}
whenever the limit exists, where $\pi(x)$ denotes the number
of primes not exceeding $x$.

Our main result gives a complete description of the primes
at which the balancing and Lucas-balancing sequences are
Dold or realizable.

\medskip
\noindent
\begin{theorem}
	\normalfont
	Let $B$ and $C$ be the balancing and Lucas-balancing
	sequences, respectively. Then
	\begin{align*}
		\mathbb G_D(B)=\mathbb G_R(B)
		&=\{3\}\cup\{p\in\mathbb P:p\equiv 1,7\pmod 8\},\\
		\mathbb G_D(C)
		&=\{3\}\cup\{p\in\mathbb P:p\not\equiv 3\pmod 8\},\\
		\mathbb G_R(C)&=\mathbb P\setminus\mathbb P_C.
	\end{align*}
	The corresponding natural densities are $1/2$, $3/4$, and
	$7/12$, respectively, with
	$\delta_{\mathbb P}(\mathbb P_C)=5/12$.
\end{theorem}

Chuysurichay et al.~\cite{CJPW2026} studied Dold
congruences and realizability for Fibonacci and Lucas
sequences. However, their methods do not directly apply
to our setting, which involves a different quadratic
field. Consequently, some of the arguments need to be
adapted to our setting, and we develop these modifications
in this paper.

\section{Ranks of apparition and valuations}

Let $\varphi(p)$ and $\lambda(p)$ denote the least positive integers $n$ such that $p\mid B_n$ and $p\mid C_n$, respectively. These are the ranks of apparition of $p$ in $B$ and $C$. If no such index exists, the  rank is infinite.

For an odd prime $p$, choose a square root of $2$ in $\mathbb F_{p^2}$ and let $\alpha$ and $\beta$ denote
the reductions of $3+2\sqrt{2}$ and $3-2\sqrt{2}$, respectively.Since $(\alpha-\beta)^2=32$ and $\alpha\beta=1$, the two reductions are distinct and $\beta=\alpha^{-1}$. Let $d(p)$ denote the multiplicative order of $\alpha$ in $\mathbb F_{p^2}^{\times}$. The value of $d(p)$ depends on whether $2$ is a quadratic
residue modulo $p$. More precisely, we have the following  cases

\begin{itemize}
	\item \textbf{Split case.}
	If $\left(\frac{2}{p}\right)=1$, then
	$\sqrt{2}\in\mathbb F_p$, so
	$\alpha\in\mathbb F_p^\times$. Hence
	$d(p)\mid p-1$.
	
	\item \textbf{Nonsplit case.}
	If $\left(\frac{2}{p}\right)=-1$, then the
	Frobenius map $x\mapsto x^p$ interchanges the
	two square roots of $2$. Consequently,
	$\alpha^p=\beta=\alpha^{-1}$, and hence
	$d(p)\mid p+1$.
\end{itemize}

The choice of the square root of $2$ does not affect $d(p)$,
since replacing $\sqrt{2}$ by $-\sqrt{2}$ replaces
$\alpha$ by $\alpha^{-1}$. Thus, in both cases, we have
\begin{equation*}
d(p)\mid p-\left(\frac{2}{p}\right).	
\end{equation*}
Patel and Ray~\cite[Theorem~2.1]{PatelRay2016} proved the rank-divisibility criterion for balancing numbers modulo
any positive integer. We give an alternative proof for odd primes, which also helps us obtain the corresponding result for Lucas-balancing numbers.

\begin{lemma}\label{L2.1}
	\normalfont
	Let $p$ be an odd prime and $n\geq 1$. Then $p\mid B_n$
	if and only if $d(p)\mid 2n$. Also, $p\mid C_n$ if and
	only if $\alpha^{2n}=-1$ in $\mathbb F_{p^2}$.
\end{lemma}

\begin{proof}
Using the Binet formulas, we have $B_n=\frac{\alpha^n-\alpha^{-n}}{\alpha-\alpha^{-1}} \,\, \text{and} \,\,
2C_n=\alpha^n+\alpha^{-n}$. Since $\alpha\ne\alpha^{-1}$ and $p$ is odd, we obtain $p\mid B_n$ if and only if  $\alpha^n=\alpha^{-n}$, which is equivalent to $\alpha^{2n}=1$. By the definition of $d(p)$, this is equivalent to $d(p)\mid 2n$. Similarly, $p\mid C_n$ if and only if $\alpha^n+\alpha^{-n}=0$, which is equivalent to $\alpha^{2n}=-1$.
\end{proof}

\begin{lemma}\label{L2.2}
\normalfont For every odd prime $p$, we have
\begin{equation*}
	\varphi(p)=\frac{d(p)}{\gcd(d(p),2)}
\quad\text{and}\quad
\varphi(p)\mid p-\left(\frac{2}{p}\right).	
\end{equation*}
Moreover, $\lambda(p)$ is finite if and only if $4\mid d(p)$.
In this case, $\lambda(p)=\frac{\varphi(p)}{2}$, and $p\mid C_n$ precisely when $n$ is an odd multiple of $\lambda(p)$.
\end{lemma}

\begin{proof}
By Lemma~\ref{L2.1}, $\varphi(p)$ is the least positive integer $n$ such that $d(p)\mid 2n$. Therefore, $\varphi(p)=\frac{d(p)}{\gcd(d(p),2)}$.
Since $\varphi(p)\mid d(p)$ and $d(p)\mid p-\left(\frac{2}{p}\right)$, we get $\varphi(p)\mid p-\left(\frac{2}{p}\right)$.
	
	The order of $\alpha^2$ is $\varphi(p)$. Thus,
	$\langle\alpha^2\rangle$ contains $-1$ precisely when
	$\varphi(p)$ is even, since $-1$ is the unique element
	of order $2$ in $\mathbb F_{p^2}^{\times}$.
	From the formula for $\varphi(p)$, this happens precisely
	when $4\mid d(p)$. By Lemma~\ref{L2.1}, this is exactly
	the condition for $\lambda(p)$ to be finite.
	
	Now suppose that $4\mid d(p)$. Then
	\[
	-1=(\alpha^2)^{\varphi(p)/2}.
	\]
	Using Lemma~\ref{L2.1}, we obtain
	\[
	p\mid C_n
	\quad\text{if and only if}\quad
	n\equiv\frac{\varphi(p)}{2}\pmod{\varphi(p)}.
	\]
	Hence, $\lambda(p)=\varphi(p)/2$, and $p\mid C_n$
	precisely when $n$ is an odd multiple of $\lambda(p)$.
\end{proof}

\begin{proposition}\label{P2.3}
	\normalfont
	For every odd prime $p$,
	\[
	p\in\GD(B)\iff \varphi(p)\mid p-1.
	\]
	Moreover, $p\in\GD(C)$ if and only if $\lambda(p)=\infty$,
	or $\lambda(p)<\infty$ and $2\lambda(p)\mid p-1$.
\end{proposition}

\begin{proof}
	Fix an odd prime $p$. Let $r=\varphi(p)$ and
	$c_B=v_p(B_r)$. By Lemma~\ref{L2.1}, $p\mid B_n$ if and only
	if $r\mid n$. By Lemma~\ref{L2.2}, $p\nmid r$.
	Since $B_n=U_n(6,1)$ and $p\nmid 32$, Sanna's valuation
	formula~\cite[Corollary~1.6]{Sanna2016} gives
	\[
	v_p(B_{rk})=c_B+v_p(k)\qquad(k\ge1).
	\]
	
	If $\lambda(p)=\infty$, then $[C]_p$ is the constant sequence
	$1$, so $p\in\GD(C)$. Suppose now that $t=\lambda(p)<\infty$
	and put $c_C=v_p(C_t)$. By Lemma~\ref{L2.2}, $r=2t$ and
	$p\mid C_n$ precisely when $n$ is an odd multiple of $t$.
	For odd $k$, we have $p\nmid B_{tk}$ because $r\nmid tk$.
	The identity $B_{2n}=2B_nC_n$, obtained from the Binet
	formulas, therefore gives
	\[
	v_p(C_{tk})=v_p(B_{2tk})=c_B+v_p(k).
	\]
	Taking $k=1$ shows that $c_C=c_B$. Hence
	$v_p(C_{tk})=c_C+v_p(k)$ for every odd $k$.
	
	For a positive integer $d$, let $I_d(n)$ be $1$ when $d\mid n$
	and $0$ otherwise. Its M\"obius transform is $1$ at $n=d$
	and $0$ at every other index, since
	\[
	\mathcal{L}_n(I_d)
	=
	\begin{cases}
		\displaystyle\sum_{\ell\mid n/d}\mu(\ell),& d\mid n,\\
		0,& d\nmid n.
	\end{cases}
	\]
	For $c\ge1$, define
	\[
	A_0(c)=p^c-1,\qquad
	A_j(c)=p^{c+j-1}(p-1)\quad(j\ge1).
	\]
	Since $1+\sum_{j=0}^{u}A_j(c)=p^{c+u}$, the valuation formula
	for $B$ gives the pointwise identity
	\[
	[B]_p=1+\sum_{j\ge0}A_j(c_B)I_{rp^j}.
	\]
	Similarly, when $t<\infty$, the valuation formula for $C$
	gives
	\[
	[C]_p=1+\sum_{j\ge0}A_j(c_C)
	\bigl(I_{tp^j}-I_{2tp^j}\bigr).
	\]
	Here $I_{tp^j}-I_{2tp^j}$ selects the odd multiples of
	$tp^j$, and both sums are finite at every fixed index.
	
	For $B$, the transform at $rp$ equals
	$A_1(c_B)=p^{c_B}(p-1)$. Since $p\nmid r$, the condition
	$rp\mid A_1(c_B)$ forces $r\mid p-1$. Conversely, if
	$r\mid p-1$, then $r\mid A_0(c_B)$ and
	$rp^j\mid A_j(c_B)$ for every $j\ge1$. The constant term
	contributes only at index $1$, so $p\in\GD(B)$.
	
	For $C$ with finite rank, the transform at $2tp$ equals
	$-A_1(c_C)$. Since $2t=r$ and $p\nmid r$, the condition
	$2tp\mid A_1(c_C)$ forces $2t\mid p-1$. Conversely, if
	$2t\mid p-1$, then $2t\mid A_0(c_C)$ and
	$2tp^j\mid A_j(c_C)$ for every $j\ge1$. These divisibilities
	also give $tp^j\mid A_j(c_C)$ for every $j\ge0$.
	Thus all the Dold congruences hold.
\end{proof}

\begin{lemma}\label{T2.4}
	\normalfont
	For an odd prime $p$, we have $\lambda(p)<\infty$ if
	$p\equiv3\pmod8$, and $\lambda(p)=\infty$ if
	$p\equiv5$ or $7\pmod8$.
\end{lemma}

\begin{proof}
	By Lemma~\ref{L2.2}, $\lambda(p)<\infty$ if and only if
	$4\mid d(p)$.
	
	If $p\equiv7\pmod8$, then $\left(\frac{2}{p}\right)=1$,
	so $d(p)\mid p-1$. Since $v_2(p-1)=1$, we have
	$4\nmid d(p)$ and hence $\lambda(p)=\infty$.
	
	Now suppose that $p\equiv3$ or $5\pmod8$. In both cases
	$\left(\frac{2}{p}\right)=-1$. Put $\gamma=1+\sqrt2$,
	so that $\alpha=\gamma^2$. In $\mathbb F_{p^2}$, Frobenius
	gives
	\[
	\gamma^p=1-\sqrt2=-\gamma^{-1}.
	\]
	Thus $\gamma^{p+1}=-1$. If $e$ denotes the order of
	$\gamma$, then $e\mid 2(p+1)$ and $e\nmid p+1$. The odd
	parts of $2(p+1)$ and $p+1$ are equal, so
	$v_2(e)=v_2(p+1)+1$. Since $\alpha=\gamma^2$ and $e$ is
	even, we have $d(p)=e/2$. Therefore
	\[
	v_2(d(p))=v_2(p+1).
	\]
	This valuation is $2$ when $p\equiv3\pmod8$ and $1$ when
	$p\equiv5\pmod8$. The result follows from Lemma~\ref{L2.2}.
\end{proof}

It remains to consider primes $p\equiv1\pmod8$. Let $\rho(p)$
be the rank of apparition of $p$ in the Pell sequence
$U_n(2,-1)$. The roots of $x^2-2x-1$ are
$\gamma=1+\sqrt2$ and $\overline{\gamma}=1-\sqrt2$.
By the Binet formula, $\rho(p)$ is the multiplicative order
of $\gamma/\overline{\gamma}=-\alpha$ modulo $p$.
Since $(-\alpha)^2=\alpha^2$, we have
\[
4\mid \rho(p) \iff 4\mid d(p).
\]
Thus, by Lemma~\ref{L2.2}, a prime $p\equiv1\pmod8$
divides some $C_n$ if and only if its Pell rank is divisible
by $4$. Moree's Table~I.1 gives the relevant split-prime
densities~\cite[Table~I.1]{Moree}. We also derive the required
density directly from the power-residue conditions on $\gamma$.

\begin{lemma}\label{L2.5}
	\normalfont
	For every integer $m\ge3$, the element $\gamma=1+\sqrt2$
	is not a square in $K=\mathbb Q(\zeta_{2^m})$.
\end{lemma}

\begin{proof}
	We use the argument in the proof of Moree's
	Lemma~3(i)~\cite{Moree}. Let $F=\mathbb Q(\sqrt2)$.
	Since $N_{F/\mathbb Q}(\gamma)=-1$, the element $\gamma$
	cannot be a square in $F$, because the norm of a square
	in $F$ is a square in $\mathbb Q$.
	
	Since $\sqrt2=(\sqrt\gamma)^2-1$, we have
	$F\subseteq\mathbb Q(\sqrt\gamma)$. Thus
	$[\mathbb Q(\sqrt\gamma):\mathbb Q]=4$, and the minimal
	polynomial of $\sqrt\gamma$ is $X^4-2X^2-1$.
	The field $\mathbb Q(\sqrt\gamma)$ is real, whereas this
	polynomial has nonreal roots. Hence
	$\mathbb Q(\sqrt\gamma)/\mathbb Q$ is not normal.
	
	Every subfield of the abelian extension $K/\mathbb Q$
	is normal over $\mathbb Q$. Thus $\sqrt\gamma\notin K$,
	which proves that $\gamma\notin K^2$.
\end{proof}

\begin{proposition}\label{P2.6}
	\normalfont
	Let $A\ge3$ and $0\le T\le A-1$ be integers. The set of
	primes $p\equiv1\pmod{2^A}$ for which $\gamma$ is a
	$2^T$-th power in $\mathbb F_p^\times$ has natural density
	$2^{-(A-1+T)}$ within the primes. The power condition is
	independent of the choice of the square root of $2$ modulo $p$.
\end{proposition}

\begin{proof}
	For $T=0$, the result is the density of the primes in the
	progression $1\pmod{2^A}$. Assume $T\ge1$. Put
	$K=\mathbb Q(\zeta_{2^A})$ and $L=K(x)$, where
	$x^{2^T}=\gamma$.
	
	Since $K$ contains all $2^T$-th roots of unity, $L$ is the
	splitting field of $X^{2^T}-\gamma$ over $K$. The map
	\[
	\operatorname{Gal}(L/K)\longrightarrow \mu_{2^T},
	\qquad \sigma\longmapsto \frac{\sigma(x)}{x},
	\]
	is an injective homomorphism, where $\mu_{2^T}$ denotes
	the group of $2^T$-th roots of unity. If its image had
	order $2^j$ with $j<T$, then $x^{2^j}$ would be fixed by
	every element of $\operatorname{Gal}(L/K)$ and would
	therefore belong to $K$. This would make
	$\gamma=(x^{2^j})^{2^{T-j}}$ a square in $K$, contrary to
	Lemma~\ref{L2.5}. Thus $[L:K]=2^T$.
	
	The other conjugate of $\gamma$ is
	$\overline{\gamma}=-\gamma^{-1}$. Since $T+1\le A$, the
	element $\zeta_{2^{T+1}}/x$ belongs to $L$ and is a
	$2^T$-th root of $\overline{\gamma}$. Its products with
	the $2^T$-th roots of unity give all the other roots of
	$X^{2^T}-\overline{\gamma}$. Hence every
	$\mathbb Q$-embedding of $L$ maps $L$ onto itself,
	so $L/\mathbb Q$ is Galois.
	
	Let $p$ be an odd prime unramified in $L$. It splits
	completely in $K$ exactly when $p\equiv1\pmod{2^A}$.
	In that case, the residue field at every prime of $K$
	above $p$ is $\mathbb F_p$. Since this field contains
	all $2^T$-th roots of unity, the reduction of
	$X^{2^T}-\gamma$ splits completely if and only if
	$\gamma$ is a $2^T$-th power in $\mathbb F_p^\times$.
	The reduced roots are distinct, since $p$ is odd and
	$\gamma$ is a unit, so this splitting is equivalent
	to trivial Frobenius in $L/K$ at that prime.
	
	Changing the square root of $2$ replaces $\gamma$ by
	$-\gamma^{-1}$. This preserves the power condition
	because $-1$ is a $2^T$-th power in $\mathbb F_p^\times$
	when $2^{T+1}\mid p-1$. Thus the stated primes are exactly
	the primes that split completely in $L$, apart from
	finitely many ramified primes. By the Chebotarev density
	theorem, their natural density is
	\[
	\frac{1}{[L:\mathbb Q]}
	=\frac{1}{2^T\,2^{A-1}}
	=2^{-(A-1+T)}.
	\]
\end{proof}

\begin{corollary}\label{C2.8}
	\normalfont
	For every integer $a\ge3$, the set of primes $p$ such that
	$v_2(p-1)=a$ and $\gamma$ is a $2^{a-2}$-th power modulo $p$
	has natural density $2^{-(2a-2)}$ within the primes.
	Moreover, the set of primes $p\equiv1\pmod8$ for which
	$\gamma$ is not a $2^{v_2(p-1)-2}$-th power modulo $p$
	has natural density $1/6$ within all primes.
\end{corollary}

\begin{proof}
	Fix an integer $a\ge3$. Apply Proposition~\ref{P2.6} with
	$T=a-2$, first with $A=a$ and then with $A=a+1$.
	The primes $p\equiv1\pmod{2^a}$ for which $\gamma$ is a
	$2^{a-2}$-th power modulo $p$ have density $2^{-(2a-3)}$.
	The corresponding primes $p\equiv1\pmod{2^{a+1}}$ have
	density $2^{-(2a-2)}$. Since $v_2(p-1)=a$ exactly when
	$p\equiv1\pmod{2^a}$ and $p\not\equiv1\pmod{2^{a+1}}$,
	the required density is
	\[
	2^{-(2a-3)}-2^{-(2a-2)}=2^{-(2a-2)}.
	\]
	
	By the prime number theorem in arithmetic progressions,
	the set of primes satisfying $v_2(p-1)=a$ has density
	\[
	2^{-(a-1)}-2^{-a}=2^{-a}.
	\]
	Thus the primes in this set for which $\gamma$ is not a
	$2^{a-2}$-th power modulo $p$ have density
	\[
	2^{-a}-2^{-(2a-2)}.
	\]
	
	For any $N\ge4$, the primes in the omitted cases $a\ge N$
	lie in the progression $p\equiv1\pmod{2^N}$, which has
	density $2^{-(N-1)}$. This bound tends to zero as
	$N\to\infty$, so we can sum the densities over $a\ge3$.
	The resulting density is
	\[
	\sum_{a=3}^{\infty}\left(2^{-a}-2^{-(2a-2)}\right)
	=\frac14-\frac1{12}
	=\frac16.
	\]
\end{proof}

Let $S$ and $P$ be sets of primes, and suppose that $P$
has positive natural density within the primes. The relative
natural density of $S$ in $P$ is
\[
\delta_P(S)
=\lim_{x\to\infty}
\frac{\#\{p\le x:p\in S\cap P\}}
{\#\{p\le x:p\in P\}},
\]
provided the limit exists.

\begin{theorem}\label{T2.9}
	\normalfont
	Let $P_1=\{p\in\mathbb P:p\equiv1\pmod8\}$. Then
	\[
	\delta_{P_1}(\mathbb P_C)=\frac23.
	\]
	Moreover, the natural density of $\mathbb P_C$ within all
	primes is
	\[
	\delta_{\mathbb P}(\mathbb P_C)=\frac5{12}.
	\]
\end{theorem}

\begin{proof}
	Let $p\in P_1$ and write $p-1=2^a m$, where $a\ge3$ and
	$m$ is odd. Choose a primitive root $g$ modulo $p$ and
	write $\gamma=g^k$ in $\mathbb F_p^\times$. Since
	$\alpha=\gamma^2$, we have $\alpha=g^{2k}$ and
	\[
	d(p)=\operatorname{ord}_p(\alpha)
	=\frac{p-1}{\gcd(p-1,2k)}.
	\]
	The denominator contains a factor $2^{a-1}$ exactly when
	$2^{a-2}\mid k$. Thus
	\[
	4\mid d(p)\iff 2^{a-2}\nmid k.
	\]
	Since $g$ generates $\mathbb F_p^\times$ and
	$2^{a-2}\mid p-1$, the condition $2^{a-2}\mid k$ is
	equivalent to $\gamma$ being a $2^{a-2}$-th power in
	$\mathbb F_p^\times$. Therefore, by Lemma~\ref{L2.2},
	\[
	p\in\mathbb P_C
	\iff \lambda(p)<\infty
	\iff \gamma\text{ is not a }2^{a-2}\text{-th power modulo }p.
	\]
	Corollary~\ref{C2.8} now gives
	$\delta_{\mathbb P}(\mathbb P_C\cap P_1)=1/6$.
	By the prime number theorem in arithmetic progressions,
	$\delta_{\mathbb P}(P_1)=1/4$. Hence
	\[
	\delta_{P_1}(\mathbb P_C)
	=\frac{\delta_{\mathbb P}(\mathbb P_C\cap P_1)}
	{\delta_{\mathbb P}(P_1)}
	=\frac{1/6}{1/4}
	=\frac23.
	\]
	
	By Lemma~\ref{T2.4}, every prime $p\equiv3\pmod8$ divides
	some term of $C$, and no prime $p\equiv5$ or $7\pmod8$
	divides a term. The recurrence also shows that every $C_n$
	is odd. Thus $\mathbb P_C$ is the disjoint union of
	$\mathbb P_C\cap P_1$ and the primes congruent to $3$ modulo
	$8$. The latter set has natural density $1/4$ within the
	primes, so
	\[
	\delta_{\mathbb P}(\mathbb P_C)
	=\frac16+\frac14
	=\frac5{12}.
	\]
\end{proof}

The density $5/12$ also follows from Moree's
theorem~\cite[Theorem~1]{Moree}, applied to the unit
$\alpha=(1+\sqrt2)^2$ in $\mathbb Q(\sqrt2)$.
Since $\alpha^n+\beta^n=2C_n$, the prime-divisor sets of
the two sequences differ only at $2$ and have the same
natural density.

\begin{corollary}\label{C2.10}
	\normalfont
	The sets of Dold primes for the balancing and Lucas-balancing
	sequences are
	\[
	\GD(B)=\{3\}\cup\{p\in\PP:p\equiv1\text{ or }7\pmod8\}
	\]
	and
	\[
	\GD(C)=\{3\}\cup
	\bigl(\PP\setminus\{p\in\PP:p\equiv3\pmod8\}\bigr).
	\]
	Their natural densities within the primes are
	\[
	\delta_{\PP}(\GD(B))=\frac12,
	\qquad
	\delta_{\PP}(\GD(C))=\frac34.
	\]
\end{corollary}

\begin{proof}
	First consider $p=2$. Since $B_1=1$ and $B_2=6$, we have
	\[
	\mathcal L_2([B]_2)
	=2^{v_2(B_2)}-2^{v_2(B_1)}
	=2-1=1.
	\]
	Thus $2\notin\GD(B)$. The recurrence for $C$ gives
	$C_{n+1}\equiv C_{n-1}\pmod2$. Since $C_0=1$ and $C_1=3$,
	every term of $C$ is odd. Hence $[C]_2$ is the constant
	sequence $1$, whose M\"obius transform vanishes for every
	$n>1$. Therefore $2\in\GD(C)$.
	
	At $p=3$, the values $B_1=1$, $B_2=6$, and $C_1=3$ give
	$\varphi(3)=2$ and $\lambda(3)=1$. Since
	$\varphi(3)=2\lambda(3)=3-1$, Proposition~\ref{P2.3}
	gives $3\in\GD(B)\cap\GD(C)$.
	
	Now suppose that $p\equiv1$ or $7\pmod8$. Then $p$ is split,
	so $\varphi(p)\mid p-1$ by Lemma~\ref{L2.2}. If
	$\lambda(p)<\infty$, the same lemma gives
	$2\lambda(p)=\varphi(p)$. Thus Proposition~\ref{P2.3}
	gives $p\in\GD(B)\cap\GD(C)$.
	
	If $p\equiv3$ or $5\pmod8$, then $p$ is nonsplit, so
	$\varphi(p)\mid p+1$ by Lemma~\ref{L2.2}. If $p\in\GD(B)$,
	then Proposition~\ref{P2.3} also gives $\varphi(p)\mid p-1$.
	Consequently,
	\[
	\varphi(p)\mid\gcd(p-1,p+1)=2.
	\]
	Since $B_1=1$ and $B_2=6$, the only odd prime for which
	$\varphi(p)\mid2$ is $3$. This proves the formula for
	$\GD(B)$.
	
	For $C$, Lemma~\ref{T2.4} gives $\lambda(p)=\infty$ when
	$p\equiv5\pmod8$. Hence every prime in this class belongs
	to $\GD(C)$. If $p\equiv3\pmod8$, then $\lambda(p)<\infty$
	and $2\lambda(p)=\varphi(p)$. Proposition~\ref{P2.3}
	therefore gives $p\in\GD(C)$ exactly when
	$\varphi(p)\mid p-1$. As shown above, this holds only for
	$p=3$ among the nonsplit primes. This proves the formula
	for $\GD(C)$.
	
	By the prime number theorem in arithmetic progressions,
	each reduced residue class modulo $8$ has natural density
	$1/4$ within the primes. The individual primes $2$ and $3$
	do not affect the densities. Thus $\GD(B)$ has density
	$2/4=1/2$, and $\GD(C)$ has density $3/4$.
\end{proof}

\begin{corollary}\label{C2.11}
	\normalfont
	For the balancing sequence $B$, we have $\GR(B)=\GD(B)$.
	For the Lucas-balancing sequence $C$, we have
	\[
	\GR(C)=\PP\setminus\mathbb P_C.
	\]
	Consequently,
	\[
	\delta_\PP(\GR(B))=\frac12,
	\qquad
	\delta_\PP(\GR(C))=\frac7{12}.
	\]
\end{corollary}

\begin{proof}
	For every odd prime $p$, the expansion of $[B]_p$ in the
	proof of Proposition~\ref{P2.3} shows that
	$\mathcal L_n([B]_p)\ge0$ for all $n\ge1$. Thus $B$ is
	realizable at an odd prime $p$ exactly when it is Dold at
	$p$. Since $2\notin\GD(B)$ by Corollary~\ref{C2.10}, we
	obtain $\GR(B)=\GD(B)$. In particular, $\GR(B)$ has
	natural density $1/2$ within the primes.
	
	If $p\notin\mathbb P_C$, then $[C]_p$ is the constant
	sequence $1$, which is realizable. Now let
	$p\in\mathbb P_C$ and put $t=\lambda(p)$. Since every
	$C_n$ is odd, the prime $p$ is odd. By Lemma~\ref{L2.2},
	the only divisor of $2t$ at which $p$ divides a term of
	$C$ is $t$. Thus, with $c=v_p(C_t)\ge1$, we have
	\[
	\mathcal L_{2t}([C]_p)
	=\sum_{d\mid 2t}\mu\!\left(\frac{2t}{d}\right)
	+\mu(2)(p^c-1)
	=1-p^c<0.
	\]
	Hence $C$ is not realizable at $p$. This proves
	$\GR(C)=\PP\setminus\mathbb P_C$. By Theorem~\ref{T2.9},
	\[
	\delta_\PP(\GR(C))
	=1-\delta_\PP(\mathbb P_C)
	=1-\frac5{12}
	=\frac7{12}.
	\]
\end{proof}

\begin{proof}[Proof of Theorem~\ref{A}]
	Corollary~\ref{C2.10} gives the sets $\GD(B)$ and $\GD(C)$
	and their densities. Corollary~\ref{C2.11} gives
	$\GR(B)=\GD(B)$ and $\GR(C)=\PP\setminus\mathbb P_C$.
	Theorem~\ref{T2.9} gives
	$\delta_{\PP}(\mathbb P_C)=5/12$, so
	$\delta_{\PP}(\GR(C))=7/12$. This proves all three assertions.
\end{proof}

\begin{proposition}\label{P2.12}
	\normalfont
	For an integer sequence $a$, let $\operatorname{Fail}(a)$
	denote the least positive integer $M$ for which $Ma$ is
	Dold, if such an integer exists. For every odd prime $p$,
	\[
	\operatorname{Fail}([B]_p)
	=\frac{\varphi(p)}{\gcd(\varphi(p),p-1)}
	\]
	and
	\[
	\operatorname{Fail}([C]_p)
	=
	\begin{cases}
		1,&\lambda(p)=\infty,\\[2mm]
		\dfrac{2\lambda(p)}{\gcd(2\lambda(p),p-1)},
		&\lambda(p)<\infty.
	\end{cases}
	\]
	At $p=2$, we have $\operatorname{Fail}([B]_2)=2$ and
	$\operatorname{Fail}([C]_2)=1$.
\end{proposition}

\begin{proof}
	Let $p$ be odd and put $r=\varphi(p)$ and $c=v_p(B_r)$.
	By the proof of Proposition~\ref{P2.3}, the transform of
	$[B]_p$ is $1$ at index $1$, $p^c-1$ at index $r$, and
	$p^{c+j-1}(p-1)$ at index $rp^j$ for $j\ge1$. It vanishes
	at all other indices.
	
	If $M[B]_p$ is Dold, the condition at index $rp$ gives
	$r\mid M(p-1)$, since $p\nmid r$. Conversely, this
	divisibility is sufficient at every index $rp^j$ with
	$j\ge1$, because $c+j-1\ge j$. It is also sufficient at
	index $r$, because $p-1\mid p^c-1$. Thus the least
	possible $M$ is $r/\gcd(r,p-1)$.
	
	If $\lambda(p)=\infty$, then $[C]_p$ is the constant
	sequence $1$ and its repair multiplier is $1$. Suppose
	that $t=\lambda(p)<\infty$, and put $c=v_p(C_t)$. The
	expansion in the proof of Proposition~\ref{P2.3} gives
	opposite contributions at $tp^j$ and $2tp^j$. Their
	absolute value is $p^c-1$ for $j=0$ and
	$p^{c+j-1}(p-1)$ for $j\ge1$. The constant term in the
	expansion contributes only at index $1$.
	
	At index $2tp$, the Dold condition for $M[C]_p$ requires
	$2t\mid M(p-1)$, since $2t=\varphi(p)$ and $p\nmid 2t$.
	Conversely, this condition suffices at all indices
	$2tp^j$ and $tp^j$, by the same divisibility argument
	used for $B$. Hence the least multiplier is
	$2t/\gcd(2t,p-1)$.
	
	Finally, every $C_n$ is odd, so $[C]_2$ is the constant
	sequence $1$. The recurrence gives $B_n\equiv n\pmod2$.
	Since $B_{2n}=2B_nC_n$, we also have
	$v_2(B_{2n})=1+v_2(B_n)$. Writing an index as an odd
	integer times a power of $2$ now gives $v_2(B_n)=v_2(n)$.
	Therefore
	\[
	[B]_2=1+\sum_{j\ge1}2^{j-1}I_{2^j},
	\]
	where $I_{2^j}(n)=1$ if $2^j\mid n$ and is zero otherwise.
	The transform of $[B]_2$ at index $2^j$ is $2^{j-1}$ for
	$j\ge1$. Apart from the entry $1$ at index $1$, all
	other entries vanish. The entry at index $2$ forces
	$M$ to be even, and $M=2$ satisfies the Dold congruences
	at every index. Thus $\operatorname{Fail}([B]_2)=2$.
\end{proof}

\section*{Disclosure of interest}
The author declares no competing interests.

\section*{Funding}
The author received no funding for this work.

\bibliographystyle{plain}
\bibliography{mybib}

@article{JaideeMossWard2026,
  author  = {Jaidee, Sawian and Moss, Patrick and Ward, Thomas},
  title   = {Local structure of classical sequences, regular primes, and dynamics},
  journal = {Research in Number Theory},
  volume  = {12},
  number  = {2},
  pages   = {54},
  year    = {2026},
  doi     = {10.1007/s40993-026-00740-3}
}

@misc{CJPW2026,
  author       = {Sompong Chuysurichay and Sawian Jaidee and Chatchawan Panraksa and Thomas Ward},
  title        = {The local Dold congruence for Fibonacci and Lucas sequences},
  year         = {2026},
  eprint       = {2609.24544},
  archivePrefix = {arXiv},
  primaryClass  = {math.NT},
  note         = {\url{https://arxiv.org/abs/2609.24544}}
}

@article{Moree,
  author  = {Moree, Pieter},
  title   = {On the prime density of {Lucas} sequences},
  journal = {Journal de Th{\'e}orie des Nombres de Bordeaux},
  volume  = {8},
  number  = {2},
  pages   = {449--459},
  year    = {1996}
}

@article{Sanna2016,
  author  = {Sanna, Carlo},
  title   = {The $p$-adic valuation of Lucas sequences},
  journal = {Fibonacci Quarterly},
  volume  = {54},
  number  = {2},
  year    = {2016},
  pages   = {118--124}
}

@article{Everest2002,
  author  = {Everest, Graham and van der Poorten, Alf J.
             and Puri, Yash and Ward, Thomas B.},
  title   = {Integer Sequences and Periodic Points},
  journal = {Journal of Integer Sequences},
  volume  = {5},
  number  = {2},
  year    = {2002},
  pages   = {Article 02.2.3}
}

@article{PatelRay2016,
  author  = {Patel, Bijan Kumar and Ray, Prasanta Kumar},
  title   = {The Period, Rank and Order of the Sequence of Balancing Numbers Modulo {$m$}},
  journal = {Mathematical Reports},
  volume  = {18},
  number  = {3},
  pages   = {395--401},
  year    = {2016}
}

\end{document}